\documentclass{amsart}
\usepackage{appendix}
\usepackage{tabularx}
\usepackage[numbers,sort&compress]{natbib}
\usepackage{color}
\usepackage[colorlinks=true,linkcolor=blue,citecolor=blue,urlcolor=blue]{hyperref}
\newtheorem{theorem}{Theorem}[section]
\newtheorem{lemma}[theorem]{Lemma}

\theoremstyle{definition}

\newtheorem{prop}[theorem]{Proposition}
\newtheorem{conj}[theorem]{Conjecture}

\theoremstyle{remark}

\numberwithin{equation}{section}
\allowdisplaybreaks[4]

\begin{document}

\title[conjugate radius bound]{Gromov's conjecture of conjugate radius bound under nonnegative Ricci curvature}


\author{Chuanhuan Li}
\address{ Shanghai Institute for Mathematics and Interdisciplinary Sciences (SIMIS), Shanghai 200433, China \newline
${\quad}$ Research Institute of Intelligent Complex Systems, Fudan University, Shanghai 200433, China}
\curraddr{}
\email{chli@simis.cn}
\thanks{}




\date{}

\dedicatory{}

\begin{abstract}
We prove that every complete, connected, noncompact Riemannian $n$-manifold ($n\geq3$) without boundary with scalar curvature at least $n(n-1)$ and nonnegative Ricci curvature has conjugate radius at most $\pi\sqrt{(n-2)/n}$. This confirms Gromov's conjecture \cite{Gro25} under the additional assumption of nonnegative Ricci curvature.

\end{abstract}

\maketitle

\section{Introduction}

For a complete Riemannian manifold $(M,g)$, let $\operatorname{conj}_g(x)$ denote the infimum of the first conjugate times along unit-speed geodesics issuing from $x$, with value $+\infty$ when no such conjugate point exists, and set
\begin{align}
	\operatorname{conj}(M,g)=\inf_{x\in M}\operatorname{conj}_g(x).\notag
\end{align}
Green \cite{Gre63} proved that a closed $n$-dimensional Riemannian manifold with average scalar curvature $s>0$ satisfies
\begin{align}
	{\rm conj}(M,g)\le\pi\sqrt{\frac{n(n-1)}{s}},
\end{align}
with equality precisely for metrics of constant positive sectional curvature. For complete noncompact manifolds with $\operatorname{Scal}_g\ge n(n-1)$, Shen \cite{she01} proposed the strict inequality $\operatorname{conj}(M,g)<\pi$. He established the non-strict bound, in particular, under a Ricci lower bound and subexponential volume growth.

Zhu \cite{Zhu22} proved the non-strict bound under the additional assumption of nonnegative Ricci curvature. Kwong \cite{Kwo25} established Green's estimate and rigidity for complete finite-volume manifolds with integrable negative Ricci curvature on the unit tangent bundle, including the Ricci-lower-bound setting discussed in \cite{Gro25}. Ge and Zhang \cite{GZ26} obtained $\operatorname{conj}(M,g)\le\pi$ when the bottom of the Laplacian spectrum is zero; they also proved an estimate for the average scalar curvature on finite-volume manifolds, with constant-curvature rigidity under integrability of the negative part of scalar curvature.  Ge and the author  \cite{GL26} resolved Shen’s conjecture in dimension three by proving the unconditional estimate ${\rm conj}(M,g)\le\frac{2\pi}{3}$ for complete noncompact manifolds with $\operatorname{Scal}_g\ge6$. Li \cite{Li26} also obtains an upper bound of conjugate radius under  biRicci curvature bounded below in dimensions $3$ to $5$.

In \cite{Gro25}, Gromov conjectured a sharp bound for the conjugate radius, which states that
\begin{conj}\label{conj}
     Let $(M^{n},g),n\geq3,$ be a complete, connected, noncompact Riemannian manifold without boundary. If ${\rm Scal}_{g}\geq n(n-1)$, then 
    $${\rm conj}(M,g)\leq \pi\sqrt{\frac{n-2}{n}}.$$
    Equality is attained on $\mathbb{S}^{n-1}(\sqrt{\frac{n-2}{n}})\times\mathbb{R}$ with its product metric.
\end{conj}
In dimension four, Li \cite{Li26} establishes a sharp bound for the conjugate radius under a positive lower bound on biRicci curvature, which answers Gromov's conjecture under an assumption of biRicci curvature.

In this paper, we establish a sharp upper bound for the conjugate radius under nonnegative Ricci curvature and a positive scalar curvature lower bound. Our proof adapts Green’s method by restricting the normal variations to an $(n-2)$-dimensional subspace. More precisely, we prove the following theorem.

\begin{theorem}\label{thm1.1}
    Let $(M^{n},g),n\geq3,$ be a complete, connected, noncompact Riemannian manifold without boundary. If ${\rm Scal}_{g}\geq n(n-1)$ and ${\rm Ric}_{g}\geq 0$, then 
    $${\rm conj}(M,g)\leq \pi\sqrt{\frac{n-2}{n}}.$$
    Equality is attained on $\mathbb{S}^{n-1}(\sqrt{\frac{n-2}{n}})\times\mathbb{R}$ with its product metric.
\end{theorem}

In fact, Theorem \ref{thm1.1} confirms Conjecture \ref{conj} under the additional assumption of nonnegative Ricci curvature.

The proof is motivated by the round cylinder, whose parallel axial
field $e$ satisfies ${\rm Ric}(e,e)=0$ and selects $n-2$ transverse normal directions along spherical geodesics. Lemma \ref{small energy} supplies an integral substitute for this field. We adapt Green's argument using these transverse directions and obtain the main inequality in Section \ref{section3}.  In Section \ref{section4}, we prove the sharp result.

${}$

{\bf Declaration of AI}. AI tools were used to assist with language editing, mathematical exposition, and the checking of parts of the arguments. The author takes full responsibility for the final manuscript, including the verification of all mathematical arguments and references.

\section{Gradient fields with small energy}
We write $\Delta={\rm div}\nabla$, use the Riemannian volume
measure in all integrals over $M$. The fields used in the index form will come from the following lemma. We recall the preliminary analytic facts needed below, some of which were used in \cite{GZ26}. Detailed proofs are included for completeness.
\begin{lemma}\label{2.1}
Let $(M^{n},g),n\geq3,$ be a complete, connected, noncompact Riemannian manifold without boundary. If
${\rm Ric}\geq 0$, then the volume of $M$ is infinite.
\end{lemma}
\begin{proof}
    Fix $p\in M$, for any $r>0$, let $B(p,r)$ denote the geodesic ball centered at $p$ with radius $r$. We choose a Lipschitz cutoff function $\chi_{p}$ satisfies
    \begin{align}
    \chi_{p}(x)=\left\{
        \begin{array}{ll}
            1, \quad &d(x,p)\leq r,\\
            0, \quad &d(x,p)\geq 2r.
        \end{array}
        \right.
    \end{align}
    and $|\nabla\chi_{p}|\leq \frac{1}{r}$ almost everywhere.

    Since ${\rm Ric}\geq 0$, by Bishop-Gromov comparison theorem, we have
    $$\frac{{\rm Vol}(B(p,2r))}{{\rm Vol}(B(p,r))}\leq 2^{n}.$$
    It follows that
    $$\frac{\int_{M}|\nabla\chi_{p}|^{2}dV_{g}}{\int_{M}\chi_{p}^{2}dV_{g}}\leq \frac{{\rm Vol}(B(p,2r))}{r^{2}{\rm Vol}(B(p,r))}\leq\frac{2^{n}}{r^{2}}.$$
    The cutoff can be approximated in $W^{1,2}$ by real compactly supported smooth functions, using mollification in finitely many charts on a neighborhood of its support. For any $\epsilon>0$, by choosing $r$ sufficiently large, we can therefore choose a nonzero real-valued function $h\in C_c^\infty(M)$ satisfying
    \begin{align}\label{h}
        \frac{\int_{M}|\nabla h|^{2}dV_{g}}{\int_{M}h^{2}dV_{g}}\leq \epsilon.
    \end{align}
    Since $(M,g)$ is complete, we can find a unit-speed minimizing geodesic $\gamma:[0,\infty)\rightarrow M$, and setting
    $$p_{i}=\gamma(2^{i}),\quad r_{i}=2^{i-2},\ \text{for  all} \quad i\in\mathbb{N}^{+}.$$
    Note that
    $$d(p_{i},p_{j})=2^{j}-2^{i}>r_{i}+r_{j},$$
    which implies the geodesic balls $B(p_{i},r_{i})$ are disjoint. Together with $B(p,1)\subset B(p_{i},2^{i}+1)$, by Bishop-Gromov comparison theorem, we have
    \begin{align}
        {\rm Vol}(B(p_{i},r_{i}))&\geq \left(\frac{r_{i}}{2^{i}+1}\right)^{n}{\rm Vol}(B(p_{i},2^{i}+1))\notag\\
        &=\left(\frac{2^{i}-2}{2^{i}+1}\right)^{n}{\rm Vol}(B(p_{i},2^{i}+1))\notag\\
        &\geq 6^{-n}{\rm Vol} (B(p,1))>0.\notag
    \end{align}
    Thus we get ${\rm Vol}(M)=\infty$.
\end{proof}

\begin{lemma}\label{small energy}
Let $(M^{n},g),n\geq3,$ be a complete, connected, noncompact Riemannian manifold without boundary and
${\rm Ric}\geq 0$. For every $\varepsilon>0$, there is a vector field $X\in C_{c}^{\infty}(TM)$ such that
\begin{equation}\label{X}
 \int_M |X|^2dV_{g}=1,\qquad
 \int_M|\nabla X|^2dV_{g}+\int_M{\rm Ric}(X,X)dV_{g}\le\varepsilon\int_M |X|^2dV_{g}.
\end{equation}
\end{lemma}
\begin{proof}
    We consider heat equation with initial value $h$ defined in \eqref{h}.
    \begin{align}
        \frac{\partial}{\partial t}u=\Delta u, \quad u(0)=h,
    \end{align}
    and define
    \begin{align}
        H(t)&:=\int_{M}u(t)^{2}\ dV_{g}\notag\\
        E(t)&:=\int_{M}|\nabla u(t)|^{2} \ dV_{g}\notag\\
        D(t)&:=\int_{M}(\Delta u(t))^{2}\ dV_{g}\notag.
    \end{align}
    By calculating, we obtain
    \begin{align}\label{H'}
        H^{\prime}(t)&=2\int_{M}u\cdot \partial_{t}u \ dV_{g}=-2\int_{M}|\nabla u|^{2}\ dV_{g}=-2E(t)\\
        E^{\prime}(t)&=2\int_{M}\langle \nabla u,\nabla\partial_{t}u\rangle\ dV_{g}=-2\int_{M}\Delta u\cdot \partial_{t}u\ dV_{g}=-2D(t).\label{E'}
    \end{align}
    which implies $H^{\prime}(t)\leq 0$. Thus $H(t)$ decreases to some $l\geq 0$.
    
    By semigroup theory, $u(t)$ can be expressed as
    $$u(t)=e^{t\Delta}h.$$
     For $s\ge t>0$,
$$
  \int_{M} u(t)u(s)\ dV_{g} =\int_{M} h e^{(t+s)\Delta}h\ dV_{g}
  =\int_{M} e^{\frac{t+s}{2}\Delta}h\cdot e^{\frac{t+s}{2}\Delta}h\ dV_{g}
  =H\!\left(\frac{t+s}{2}\right).
$$
Since $\frac{t+s}{2}\leq s$ and $H$ is nonincreasing, it follows that
 \begin{align}
     \int_{M}|u(t)-u(s)|^2\ dV_{g}
  =H(t)+H(s)-2H\!\left(\frac{t+s}{2}\right)
  \le H(t)-H(s)\le H(t)-l.\notag
 \end{align}
The last expression tends to zero independently of $s\ge t$.
Hence $u(t)$ is Cauchy in $L^2(M)$ as $t\to\infty$.
Write $u_\infty$ for its strong $L^2$ limit.

For each fixed $\tau>0$, the $L^2$ contraction $e^{\tau\Delta}$ preserves this
convergence, so
$$
  e^{\tau\Delta} u_\infty
  =\lim_{t\to\infty}e^{\tau\Delta} u(t)
  =\lim_{t\to\infty}u(t+\tau)=u_\infty.
$$
Then, we get
$$
  0=\frac{d}{d\tau}\int_{M}|e^{\tau\Delta} u_\infty|^2\ dV_{g}
   =-2\int_{M}|\nabla e^{\tau\Delta} u_\infty|^2 \ dV_{g}.
$$
Thus $u_\infty$ is constant by connectedness. From Lemma \ref{2.1}, $M$ has infinite volume and $u_\infty\in L^2(M)$, this constant is zero. Consequently
$$
  \lim_{t\to\infty}H(t)=0.
$$
Integrating \eqref{H'} yields
$$\int_{0}^{+\infty}E(t)dt=\int_{0}^{+\infty}-\frac{1}{2}H^{\prime}(t)dt=\frac{H(0)}{2}.$$
By \eqref{E'} $E$ is nonincreasing, so its finite integral forces $E(t)\to 0$. Integrating once more yields 
$$\int_{0}^{+\infty}D(t)dt=\int_{0}^{+\infty}-\frac{1}{2}E^{\prime}(t)dt=\frac{E(0)}{2}.$$
For any $\epsilon>0$, by choosing suitable $h\in C_{c}^{\infty}(M)$, \eqref{h} tells us that
$$\frac{\int_{0}^{+\infty}D(t)dt}{\int_{0}^{+\infty}E(t)dt}=\frac{E(0)}{H(0)}=\frac{\int_{M}|\nabla h|^{2}dV_{g}}{\int_{M}h^{2}dV_{g}}<\frac{\epsilon}{4}.$$
Thus, there exists $t_{0}>0$ satisfies $E(t_{0})>0$ and $\frac{D(t_{0})}{E(t_{0})}\leq\frac{\epsilon}{2}$. Otherwise, if for all $t>0$, $\frac{D(t)}{E(t)}>\frac{\epsilon}{2}$, then
$$\frac{\int_{0}^{+\infty}D(t)dt}{\int_{0}^{+\infty}E(t)dt}>\frac{\epsilon}{2}.$$

From \cite{Str83}, there exists a sequence $f_{k}\in C_{c}^{\infty}(M)$ such that $f_{k}\rightarrow u(t_{0})$ and $\Delta f_{k}\rightarrow \Delta u(t_{0})$ in $L^{2}$ sense as $k\rightarrow\infty$. Thus, we get
\begin{align}
    \int_{M}|\nabla f_{k}|^{2}\ d V_{g}\rightarrow E(t_{0})>0,\quad \int_{M}|\Delta f_{k}|^{2}\ d V_{g}\rightarrow D(t_{0})\quad \text{as}\quad k\rightarrow\infty.\notag
\end{align}
Taking $k$ large and denote $f=f_{k}$ yields
$$\frac{\int_{M}|\Delta f|^{2}\ d V_{g}}{\int_{M}|\nabla f|^{2}\ d V_{g}}\leq \epsilon.$$

The Bochner formula of $f$ is
$$\frac{1}{2}\Delta|\nabla f|^{2}=|\nabla^{2}f|^{2}+\langle\nabla f,\nabla\Delta f\rangle +{\rm Ric}(\nabla f,\nabla f).$$
Integrating it yields 
$$
 \int_M|\nabla^2 f|^2\ d V_{g}+\int_M{\rm Ric}(\nabla f,\nabla f)\ d V_{g}=\int_{M}|\Delta f|^{2}\ d V_{g} .
$$
Setting $X=\frac{\nabla f}{\|\nabla f\|_{L^{2}}}$, we prove \eqref{X}. 
\end{proof}

\section{Main inequality}\label{section3}
In this section, we prove the main inequality. At first, we construct the variation field with only $n-2$ effective directions.

For any smooth compactly supported vector field $X$ on $M$. If there exists a point $p\in M$ such that $X(p)\neq 0$. Then we let
$r=|X|>0$ and $e=\frac{X}{r}$. For a unit geodesic vector $v\in T_{p}M$, we let $a=\langle e,v\rangle$.

If $v\neq \pm e$, which means $|a|<1$, we define the
orthogonal projection $P=P_{e,v}$ as
$$P:\ T_{p}M\rightarrow \{e,v\}^{\perp}$$
For an orthonormal basis $E_{1},\cdots,E_{n}$ of $T_{p}M$, we have
$$\sum_{i=1}^{n}|PE_{i}|^{2}=n-2.$$
For an integer $q \geq 1$ set
$$
 F_q(e,v)=(1-a^2)^qP,\qquad Z_i=rF_q(e,v)E_i.
$$
The factor $(1-a^2)^q$ suppresses directions close to $e$ and $-e$.
At either pole the dimension of $\{e,v\}^{\perp}$ jumps to $n-1$.
To extend the weighted projection there, we write
$z=\frac{e-av}{\sqrt{1-a^2}}$
and 
$P=I-v\otimes v-z\otimes z$, where
$(u\otimes w)y=\langle w,y\rangle u$. It follows that
\begin{equation}\label{F}
 F_q(e,v)=(1-a^2)^{q-1}
 \big[(1-a^2)I-v\otimes v-e\otimes e+a(e\otimes v+v\otimes e)\big].
\end{equation}
The right hand side is polynomial in $e,v$ and equals zero at both poles.
The rank identity, extended by continuity, gives
\begin{equation}
 \sum_i|Z_i|^2=(n-2)r^2(1-a^2)^{2q}.
\end{equation}

For $X(p)=0$, we choose a smooth
$\eta:[0,\infty)\to[0,1]$ satisfies
\begin{align}
\eta(t)=\left\{
    \begin{array}{ll}
        0,\quad &t\leq 1,\\
        1,\quad &t\geq 2,
    \end{array}
    \right.
\end{align}
and let
$$\varphi_{\delta}(r)=r\eta\left(\frac{r}{\delta}\right),\ \text{for}\ \delta>0.$$
 and use the fields $Z_i^\delta=\varphi_\delta(r)F_q(e,v)E_i$, extended by zero where $X=0$. 
 

In a parallel frame the components of $v$ and $E_i$ are constant. The polynomial in \eqref{F} and its first derivative in $e$ are bounded on the product of two unit spheres, with bounds
depending only on $n,q$. Differentiating $X=re$ along the geodesic gives $\nabla_{v}X=r^{\prime}e+re^{\prime}$, recall that $\langle e,e^{\prime}\rangle=0$ and $|e|^{2}=1$, we have
$$|\nabla_vX|^2=|r'|^2+r^2|e^{\prime}|^2.$$
 Also $|\varphi_\delta|\le r$ and
$|\varphi_\delta'|=\eta(\frac{r}{\delta})+\frac{r}{\delta}\eta^{\prime}(\frac{r}{\delta})$. The product rule therefore
gives a constant $A_{n,q}$, independent of $\delta$, such that
\begin{align}\label{DX}
    \sum_i |D_s Z_i^\delta|^2\le A_{n,q}|\nabla_vX|^2 .
\end{align}

Let $SM=\{(p,v):p\in M,\ v\in T_pM,\ |v|=1\}$ be the unit tangent bundle and $d\omega_p$ be the area measure on $S_p M$ normalized to have total mass
one. The measure $d\mu(p,v)=dV_g(p)\,d\omega_p(v)$ is a constant
multiple of Liouville measure. By the invariance of $d\mu$ under
the geodesic flow $\phi_s(p,v)=(\gamma_{p,v}(s),\dot\gamma_{p,v}(s))$, we have 
\begin{align}\label{SM}
    \int_{SM}f\ d\mu=\int_{SM}f\circ\phi_{s}\ d\mu
\end{align}
for any $f\in C_{c}^{\infty}(SM)$ and $s\in\mathbb{R}$.

Based on the above variation field and the index formula, we get the following main inequality. 
\begin{prop}\label{main inequality}
Let $(M^{n},g),n\geq3,$ be a complete Riemannian manifold without boundary. Suppose $0<L<{\rm conj}(M,g)$ and $q\ge1$ is an integer. Every smooth compactly supported vector field $X$ satisfies
\begin{align}\label{main}
 (1-\theta_q)\int_M {\rm Scal}|X|^2\ dV_{g}
 &\le (n-1)(n-2)\frac{\pi^2}{L^2}\int_M |X|^2\ dV_{g} \notag\\
 &\quad +(2-n\theta_q)\int_M{\rm Ric}(X,X)\ dV_{g}
       + C_{n,q}\int_M|\nabla X|^2\ dV_{g} . 
\end{align}
where $\theta_{q}=\frac{1}{n+4q}$ and $ C_{n,q}$ is a finite constant depending only on $n$ and $q$.
\end{prop}
\begin{proof}
Fix $0<L<{\rm conj}(M,g)$. Along $\gamma=\gamma_{p,v}$ transport an orthonormal basis $E_1(0),\ldots,E_n(0)$ in parallel and put
$$
h(s)=\sin\left(\frac{\pi s}{L}\right),\qquad V_i(s)=h(s)Z_i^{\delta}(s;p,v).
$$
Then $V_{i}(0)=V_{i}(L)=0$. Since $L<{\rm conj}(M,g)$, the index form is nonnegative:
\begin{align}\label{index}
    0&\leq \sum_{i=1}^{n}I(V_{i},V_{i})= \sum_{i=1}^n\int_0^L
 \bigl(|D_s V_i|^2-
 \langle\mathrm{Rm}(V_i,v)v,V_i\rangle\bigr)\,ds\\
 &=\int_0^L \left((h')^{2}\sum_{i=1}^{n}|Z_{i}^{\delta}|^{2}+2hh'\sum_{i=1}^{n}\langle Z_{i}^{\delta},D_{s}Z_{i}^{\delta}\rangle+h^{2}\sum_{i=1}^{n}|D_{s}Z_{i}^{\delta}|^{2}\right)ds\notag\\
 &\quad -\int_0^Lh^{2}\sum_{i=1}^{n}\langle\mathrm{Rm}(Z_i^{\delta},v)v,Z_i^{\delta}\rangle\,ds\notag.
\end{align}
 Next, integrating the above on $SM$ and by \eqref{SM}, we have
 \begin{align}
     \int_{SM} \int_0^L (h')^{2}\sum_{i=1}^{n}|Z_{i}^{\delta}|^{2} ds d\mu(p,v)
     &=\int_0^L (h')^{2} \int_{SM} \sum_{i=1}^{n}|Z_{i}^{\delta}|^{2} d\mu(p,v) ds\notag\\
     &=\frac{\pi^{2}}{2L}\int_{SM} \sum_{i=1}^{n}|Z_{i}^{\delta}|^{2} d\mu(p,v);\notag\\
     \int_{SM} \int_0^L 2hh'\sum_{i=1}^{n}\langle Z_{i}^{\delta},D_{s}Z_{i}^{\delta}\rangle ds d\mu(p,v)&=\int_{SM} \sum_{i=1}^{n}\langle Z_{i}^{\delta},D_{s}Z_{i}^{\delta}\rangle d\mu(p,v)\int_0^L 2hh' ds\notag\\
     &=0; \notag\\
     \int_{SM} \int_0^L h^{2}\sum_{i=1}^{n}|D_{s}Z_{i}^{\delta}|^{2} ds d\mu(p,v)
     &=\frac{L}{2}\int_{SM} \sum_{i=1}^{n}|D_{s}Z_{i}^{\delta}|^{2}  d\mu(p,v)\notag;\\
     \int_{SM} \int_0^L h^{2}\sum_{i=1}^{n}\langle\mathrm{Rm}(Z_i^{\delta},v)v,Z_i^{\delta}\rangle ds d\mu(p,v) &=\frac{L}{2} \int_{SM} \sum_{i=1}^{n}\langle\mathrm{Rm}(Z_i^{\delta},v)v,Z_i^{\delta}\rangle d\mu(p,v).\notag
 \end{align}
 Substitute the above into \eqref{index}, we have
 \begin{align}
     \int_{SM}\sum_{i=1}^{n}\langle\mathrm{Rm}(Z_i^{\delta},v)v,Z_i^{\delta}\rangle\,d\mu\leq \frac{\pi^{2}}{L^{2}} \int_{SM} \sum_{i=1}^{n}|Z_{i}^{\delta}|^{2} d\mu+\int_{SM} \sum_{i=1}^{n}|D_{s}Z_{i}^{\delta}|^{2}  d\mu\notag.
 \end{align}
Fixed $X$ and $q$, together with \eqref{DX}, letting $\delta\rightarrow 0$, we obtain
 \begin{align}\label{inequality}
     \int_{SM}&\sum_{i=1}^{n}\langle\mathrm{Rm}(Z_i,v)v,Z_i\rangle\,d\mu\\
     &\leq \frac{\pi^{2}}{L^{2}} \int_{SM} \sum_{i=1}^{n}|Z_{i}|^{2} d\mu+ A_{n,q}\int_{SM} |\nabla_{v}X|^{2}  d\mu\notag.
 \end{align}

Next, we calculate the curvature term. Let $a=\langle e,v\rangle$ and $b=\sqrt{1-a^{2}}$. If $b>0$, we define
$$z=\frac{e-av}{b}.$$
Thus we get $|z|=1,z\perp v$ and ${\rm span}\{v,z\}={\rm span}\{e,v\}$. By choosing a suitable orthonormal basis $\{v,z,E_{3},\cdots,E_{n}\}$, we have
$$\sum_{i}^{n}\langle{\rm Rm}(PE_{i},v)v,PE_{i}\rangle={\rm Ric}(v,v)-K(v,z),$$
which implies
\begin{align}
    \sum_{i}^{n}\langle{\rm Rm}(Z_{i},v)v,Z_{i}\rangle=r^{2}(1-a^{2})^{2q}({\rm Ric}(v,v)-K(v,z)).
\end{align}
Now we fix $a$, we write
$$
 v=ae+bw,\qquad w\in S(e^\perp).
$$
It follows that $z=be-aw$, which implies $K(v,z)=K(e,w)$. We know that
\begin{align}
    &\quad \int_{SM}\sum_{i=1}^{n}\langle\mathrm{Rm}(Z_i,v)v,Z_i\rangle\,d\mu=\int_{M} \int_{S_{p}M}\sum_{i=1}^{n}\langle\mathrm{Rm}(Z_i,v)v,Z_i\rangle\,d\omega_{p}(v)dV_{g}(p)\notag\\
    &=\int_{M} \int_{-1}^{1}c_{n}(1-a^{2})^{\frac{n-3}{2}}\int_{S(e^{\perp})}\sum_{i=1}^{n}\langle\mathrm{Rm}(Z_i,v)v,Z_i\rangle\,d\omega_{\perp}\ da\ dV_{g}(p)\notag
\end{align}
where $c_{n}=\frac{{\rm Vol}(\mathbb{S}^{n-2})}{{\rm Vol}(\mathbb{S}^{n-1})}$, $\mathbb{S}^{n-1}$ is the unit sphere. $d\omega_{\perp}$ is the normalized measure of $S(e^\perp)$, which means
$$\int_{S(e^\perp)}  d\omega_{\perp}=1.$$

Let $\{e_{1},\cdots,e_{n-1}\}$ be an orthonormal basis of $S(e^\perp)$, for any $\omega=(\omega_{1},\cdots,\omega_{n})\in S(e^\perp)$, we have
\begin{align}
    {\rm Av}_{w}(\omega_{i}\omega_{j})&:=\int_{S(e^\perp)} \omega_{i}\omega_{j} d\omega_{\perp}=0\quad \text{for}\quad i\neq j\notag,\\
    {\rm Av}_{w}(\omega_{i}^{2})&:=\int_{S(e^\perp)} \omega_{i}^{2} d\omega_{\perp}=\frac{1}{n-1}, \quad \text{for all}\quad i\notag,
\end{align}
By the above, we get 
$${\rm Av}_{w}{\rm Ric}(w,w)=\frac{{\rm Scal}-{\rm Ric}(e,e)}{n-1},\quad {\rm Av}_{w}{\rm Ric}(e,w)=0,\quad  {\rm Av}_{w} K(e,w)=\frac{{\rm Ric}(e,e)}{n-1}.$$
Note that 
\begin{align}
    {\rm Ric}(v,v)&={\rm Ric}(ae+bw,ae+bw)\notag\\
    &=a^{2}{\rm Ric}(e,e)+2ab{\rm Ric}(e,w)+b^{2}{\rm Ric}(w,w)\notag,
\end{align}
it follows that
$${\rm Av}_{w}[{\rm Ric}(v,v)-K(e,w)]=\frac{(1-a^2){\rm Scal}+(na^2-2){\rm Ric}(e,e)}{n-1}.$$

We define 
$$
 \kappa_q=\int_{S_pM}(1-a^2)^{2q} d\omega_p,\qquad
 \theta_q=\frac{1}{\kappa_q}\int_{S_pM}a^2(1-a^2)^{2q} d\omega_p.
$$
Here $\kappa_q>0$ and both numbers depend only on $n,q$. Put
$\beta=2q+\frac{n-3}{2}$. Recall that
$$\frac{d}{da}\left(a(1-a^2)^{\beta+1}\right)=(1-a^2)^\beta[1-(2\beta+3)a^2],$$
The endpoint values vanish, so
integration from $-1$ to $1$ gives
\begin{equation}\label{ang:theta}
 \theta_q=
 \frac{\int_{-1}^1 a^2(1-a^2)^\beta d a}
      {\int_{-1}^1 (1-a^2)^\beta d a}
 =\frac1{2\beta+3}=\frac1{n+4q}.
\end{equation}
Thus, we have
\begin{align}\label{Curvature}
    &\quad \int_{S_{p}M}\sum_{i=1}^{n}\langle\mathrm{Rm}(Z_i,v)v,Z_i\rangle\,d\omega_{p}(v)\\
    &=\int_{S_{p}M}r^{2}(1-a^{2})^{2q}({\rm Ric}(v,v)-K(v,z))\,d\omega_{p}(v)\notag\\
    &=\int_{S_{p}M}r^{2}(1-a^{2})^{2q}{\rm Av}_{w}[{\rm Ric}(v,v)-K(e,w)]\ d\omega_{p}(v)\notag\\
    &=\frac{\kappa_q}{n-1}\bigl[(1-\theta_q){\rm Scal}|X|^2+(n\theta_q-2){\rm Ric}(X,X)\bigr].\notag
\end{align}
Recall that $\sum_{i=1}^{n}|PE_{i}|^{2}=n-2$, we obtain
\begin{align}\label{Xnorm}
    \int_{S_{p}M}\sum_{i=1}^{n}|Z_{i}|^{2}\,d\omega_{p}(v)&=(n-2)\kappa_{q}|X|^{2},\\
    \int_{S_{p}M}|\nabla_{v}X|^{2}\,d\omega_{p}(v)&=\frac{|\nabla X|^{2}}{n}.\label{nabla X}
\end{align}
Substitute \eqref{Curvature}, \eqref{Xnorm} and \eqref{nabla X} into \eqref{inequality}, we prove Proposition \ref{main inequality}.
\end{proof}

\section{Proof of Theorem}\label{section4}
In this section, we prove the main theorem.

\textbf{Proof of Theorem \ref{thm1.1}:} For every $\epsilon>0$, by Lemma \ref{small energy}, we can choose a vector field $X\in C_{c}^{\infty}(TM)$ such that
\begin{align}
 \int_M |X|^2 dV_{g}=1,\qquad
 \int_M|\nabla X|^2dV_{g}+\int_M{\rm Ric}(X,X)dV_{g}\le\varepsilon  \int_M |X|^2dV_{g}.\notag
\end{align}
From the assumption ${\rm Ric}\geq 0$, we have
\begin{align}
    \int_M|\nabla X|^2dV_{g}\le\varepsilon  \int_M |X|^2dV_{g},\quad \int_M{\rm Ric}(X,X)dV_{g}\le\varepsilon  \int_M |X|^2dV_{g}.\notag
\end{align}
Note that $0<2-n\theta_{q}<2$ and ${\rm Scal}\geq n(n-1)$. Substitute the above into \eqref{main}, we have
\begin{align}
    n(n-1)(1-\theta_{q})\leq (n-1)(n-2)\frac{\pi^{2}}{L^{2}}+(C_{n,q}+2)\epsilon.
\end{align}
Letting $\epsilon\rightarrow 0$, we get
$$n(n-1)(1-\theta_{q})\leq (n-1)(n-2)\frac{\pi^{2}}{L^{2}}.$$
Letting $q\rightarrow \infty$, then $\theta_{q}\rightarrow 0$. It follows that
$$L\leq \pi\sqrt{\frac{n-2}{n}}.$$
Since $L$ is an arbitrary constant satisfying $0<L<{\rm conj}(M,g)$, then we prove ${\rm conj}(M,g)\leq \pi\sqrt{\frac{n-2}{n}}.$

${}$

\textbf{Acknowledgments.}\ \ 
 The author would like to thank Prof. Jian Ge, Dr. Ronggang Li and Dr. Shimeng Zhang for some useful discussions. The author is supported by the China Postdoctoral Science Foundation (2026M793350). 

 ${}$


 

\end{document}